\pdfoutput=1
\documentclass[11pt]{article}

\usepackage[margin=1in]{geometry}
\usepackage[T1]{fontenc}
\usepackage{lmodern}
\usepackage{amsmath,amssymb}
\usepackage{array,booktabs,tabularx}
\usepackage{enumitem}
\usepackage{xcolor}
\usepackage{tikz}
\usepackage{graphicx}
\usepackage[normalem]{ulem}
\usetikzlibrary{arrows.meta,fit,backgrounds,calc}
\usepackage{microtype}
\usepackage{placeins}
\usepackage[numbers,sort&compress]{natbib}
\usepackage[colorlinks=true,linkcolor=black,citecolor=black,urlcolor=blue!50!black]{hyperref}

\newcolumntype{L}{>{\raggedright\arraybackslash}X}
\newcolumntype{C}{>{\centering\arraybackslash}X}
\newcolumntype{P}[1]{>{\raggedright\arraybackslash}p{#1}}

\newcommand{\dev}[2]{\begin{tabular}[t]{@{}c@{}}#1\\[-2pt]{\scriptsize #2}\end{tabular}}

\newcommand{\ncite}[1]{~\cite{#1}}

\setlist{itemsep=2pt,topsep=3pt}

\begin{document}

\title{Strong at Mathematics, Unreliable at Judgment:\\ An Experimental Study of AI in Optimization Research}
\author{Xiaotian Jiang, Dawei Li, Jiaxiang Li, Chang He and Mingyi Hong\\ University of Minnesota}
\date{}
\maketitle

\begin{abstract}
    Optimization researchers report very different experiences with large language models. The goal of this work is to complement these individual experiences with concrete evidence: we examine which research tasks in optimization theory current models can perform reliably, and where human judgment remains essential. We evaluate GPT-5.6, and partly the newer GPT-6.2, on four tasks drawn from published papers across eight areas of optimization --- auditing correctness, simplifying a proof, proving a target result, and choosing what to work on --- using published work as the reference for each. Our key finding is that the model is strong at the mathematical work but unreliable in its own judgments. It found the errors identified in later published corrections in 17 of 18 papers, substantively improved 13 of 22 proofs, and fully proved the stated targets for three of four starting papers. Yet whenever a task required a judgment, such as how serious an error is, whether a rewrite is truly simpler, or which direction is worth pursuing, its assessments could not be trusted. For example, it classified repairable omissions as fatal errors, presented every rewrite as a simplification, and changed its chosen direction when one phrase in the prompt changed. A partial rerun of the error audit with the newer GPT-6.2 showed the same pattern. These results suggest that current models can already carry out much of the mathematical work, while human experts must set the targets and make the final call wherever judgment is required.
\end{abstract}

\section{Introduction}

Ask optimization researchers today how useful large language models are in their research, and the answers can vary widely. One researcher may enthusiastically describe how a frontier model helped resolve an open research question, while another may show a model-generated argument that looks plausible but fails at a crucial step. A third, having just refereed a paper with AI assistance, may be unsure which of the many reported issues are genuine errors. A fourth may be a young researcher exploring a new area who receives a list of AI-suggested research directions but struggles to judge which are worth pursuing. Together, these experiences motivate a broader question for our community. Which parts of optimization research can these models help with, how can we make effective use of their capabilities, and what role should human researchers play?

These contrasting experiences reflect how rich and complex research in optimization theory is. Researchers refine their objectives as they learn more about a problem, move between exploration and careful analysis, and reconsider what would constitute meaningful progress. Throughout this process, they must both develop mathematical arguments and assess what those arguments establish and why they matter. A model may help substantially with one activity while requiring considerable human guidance in another. Understanding its usefulness therefore requires examining its capabilities across different research tasks.

The goal of this work is to complement these individual experiences with concrete evidence. Specifically, we examine which research tasks in optimization theory current models can perform reliably, and where human judgment remains essential. Following the distinction above, we assess both the mathematical work a model produces and the judgments it makes about that work. To this end, we evaluate \textbf{GPT-5.6} on four research tasks drawn from published papers across eight areas of optimization. We use GPT-5.6 because it was the most capable model available when this project began several months ago. As we will see, many of its outputs required extensive checking by human experts, so we could not repeat every experiment as newer models appeared. To check whether our findings carry over to a newer model, we also repeated part of the error audit with \textbf{GPT-6.2}. For each task, we specify what the model receives, what it is asked to accomplish, and how we assess its output against published work. We chose these four tasks because they follow the order in which a graduate student typically learns to do research. The student first checks the proofs in published papers, then tries to understand why the results hold and whether the proofs can be made simpler. Next, the student proves results that an advisor has stated precisely. Eventually, the student has to decide which questions are worth pursuing. Along the way, the student is given more and more freedom to explore and to develop research ability and taste. We organize the study around the following four research activities.

\begin{itemize}
  \item \textbf{Auditing correctness.} Checking whether a paper's claims follow from its stated assumptions, including dependencies hidden in constants and boundary cases that may have been overlooked.
  \item \textbf{Understanding and simplifying a proof.} Explaining why a theorem holds and finding an argument that reduces the conceptual or technical effort needed to understand it.
  \item \textbf{Proving a target result.} Finding a proof of a precisely specified statement, such as a better convergence rate, a result under weaker assumptions, or a resolution of an open problem.
  \item \textbf{Choosing what to work on.} Identifying a promising question in existing work, judging why it is worth pursuing, and developing results in that direction.
\end{itemize}

To see how capable an AI system is at each of these activities, we assess each against an appropriate reference. A later correction supplies known errors for auditing, while an original theorem and proof provide the basis for judging preservation and simplification. For tasks~3 and~4, we start from an earlier paper in a line of research and use subsequent papers as references. In task~3, the model receives a theorem statement from a later paper and must prove it without seeing the published proof. In task~4, it chooses and pursues its own direction over successive rounds, and we compare its results with the closest subsequent work. This comparison places its progress in context without treating agreement with published work as a measure of research value. We applied this approach across eight areas of optimization, including bilevel optimization, stochastic and adaptive methods, finite sums and distributed training, acceleration and higher-order methods, lower bounds, nonconvex landscapes, neural network theory, and nonlinear and convex theory.

Our results suggest answers to the three questions raised above. \emph{Which parts of research can these models help with?} GPT-5.6 is strong at the mathematical work: it found the errors identified in later corrections in 17 of 18 papers, substantively improved 13 of 22 proofs without weakening the result, and fully proved the stated targets for three of four starting papers. \emph{How can we make effective use of them?} The model was most reliable when the target was stated precisely and its output could be checked against it. Researchers therefore benefit most by stating targets precisely and by treating the model's reports as candidates to verify rather than as verdicts. \emph{What role should human researchers play?} Wherever a task required judgment, the model's assessments were unreliable: it classified repairable omissions as fatal errors, presented every rewrite as a simplification, and changed its chosen direction for two of four starting papers when one phrase in the prompt changed. In a partial rerun of the error audit, the newer GPT-6.2 labeled about as many issues fatal as GPT-5.6. Human researchers must therefore set the targets, decide which reported errors and simplifications are genuine, and judge which directions are worth pursuing.

\section{Related Works}

The rapid progress of large language models on mathematical tasks has produced a fast-growing body of work on their role in research. We group the most relevant work into three lines: reports of individual results proved with AI assistance, frameworks that automate a single step of proving or research, and studies that systematically evaluate the research ability of AI.
\paragraph{Results proved with AI.}
Researchers have used models to prove recent results in optimization theory \citep{jang2025point,kerger2026closing,derezinski2026kaczmarz,chen2026multigradient,tsoukalas2026advancing} and other fields \citep{openai2026cdc,openai2026openai} on targets they had fixed, and in one case to simplify an argument they had already found \citep{rawal2026majority}.
Most reports document a single success, and the human share ranges from checking the model's proof \citep{kerger2026closing} to passing one model's reduction to another \citep{derezinski2026kaczmarz}.
Such reports show that a model can contribute, but not how often or with how much help; we therefore fix the human input in every stage and report every outcome.

\paragraph{Frameworks for automated proving and research.}
Other work automates single steps: simplifying Lean proofs \citep{ahuja2025improver,gu2026proofoptimizer}, searching for formal proofs \citep{tsoukalas2026advancing}, verifying proofs \citep{barkallah2026pseudo}, reviewing papers \citep{dekoninck2026searching,wang2026automatedreview,bianchi2025err,jayaram2026paperassistant}, and proposing and proving new claims \citep{wang2026formaltcs,zheng2026problem}.
These works focus on building and evaluating automated systems for one step instead of measuring the model's research capability.

\paragraph{Studies of AI research ability.}
TCSExam \citep{luo2026tcsexam} and FormalTCS \citep{wang2026formaltcs} evaluate models on research tasks in theoretical computer science and check the results by machine, which requires formal targets and discards what a failed run establishes.
Priced Guidance \citep{wen2026pricedguidance} counts the bits of hints a model needs to reach a future paper's core idea.
Other studies probe single activities, such as solving easy conjectures \citep{feldman2025godel}, answering questions from unpublished research \citep{abouzaid2026firstproof}, and generating research ideas \citep{si2025novelideas,si2025ideationexecution}.
These studies mostly cover one activity and, at scale, score automatically.

Our study differs from the above works in two main respects. First, we evaluate each research activity against published human work. Most research tasks have no answer key, so existing evidence consists either of individual successes or of targets that a machine can check. Errata, original proofs, and later papers in the same line of research supply such a key, which lets us evaluate research tasks as they are actually carried out and report every outcome, including failures. Second, we examine not only the mathematical work a model produces but also the judgments it makes about that work; as our results show, it is in these judgments that human researchers remain essential.

\section{Stage 1: Finding errors in published papers}

To test whether a model can identify errors in mathematical arguments, we collected \textbf{18 published optimization papers} whose errors were later pointed out in a public correction, by the original authors for 14 papers and by other researchers for the other 4. We gave GPT-5.6 the original, uncorrected versions and disabled web search to prevent it from looking up the papers, their reviews, or their corrections during the audit.

We used an auditing prompt adapted from the \href{https://cdn.openai.com/pdf/04d1d1e4-bc75-476a-97cf-49055cd98d31/cdc_prompt.pdf}{one OpenAI released} with its Cycle Double Cover (CDC) proof\ncite{openai2026cdc}. The full prompt is given in Appendix~\ref{app:prompt-err}. The prompt also asked the model to classify the severity of each reported issue, from a fatal error to a typo. We scored a paper as a success only if the report identified \textbf{every error that the later correction points out in the paper's main results} and correctly explained each one.

\textbf{GPT-5.6 succeeded on 17 of the 18 papers.} The successes include the well-known gap in the original regret proof of \emph{Adam} (Kingma \& Ba, 2015)\ncite{kingma2015adam}, as well as subtle errors in finite-sum lower bounds\ncite{agarwal2015lower}, random dual coordinate descent on nonpolyhedral convex problems\ncite{necoara2022linear}, the implicit bias of gradient descent on separable data\ncite{soudry2018implicit}, and convexificator optimality conditions in bilevel programming\ncite{kohli2012optimistic,dempe2020multiobjective,dempe2020pessimistic}. Beyond these errors, the reports listed 715 issues in total, and GPT-5.6 labeled 243 of them fatal. On average, each report listed about 40 issues, 13.5 of them labeled fatal.

The only unsuccessful audit was of \emph{SGD-QN: Careful Quasi-Newton Stochastic Gradient Descent}\ncite{bordes2009sgdqn}. The acknowledged flaw concerned the \textbf{algorithm design}, rather than an invalid step in a proof. The scope of our prompt may help explain this result, since it focused on theorems and proofs without explicitly asking the model to examine the algorithm design.

It is worth mentioning that most of the issues labeled fatal are not covered by the later corrections. Our review found that some issues it classified as {\it fatal} could be repaired by making an omitted condition or assumption explicit. For example, Proposition~3a in Gunasekar et al.\ (2018) requires a sufficiently small step size\ncite{gunasekar2018characterizing}. The model classified the missing condition as fatal, although adding $\eta_1<1/8$ repairs the statement. Such an omission is a genuine issue in the theorem as written, but its consequences differ from those of a flaw that invalidates the main result and cannot be repaired by a local correction. We gave all 243 fatal labels to GPT-6.2 for review. After merging labels that point to the same invalid step, they correspond to 126 distinct issues. GPT-6.2 judged that 90 of them can be repaired, 49 by adding a condition or assumption and 41 by correcting a step of the proof, and that 2 are not errors. Of the remaining 34, it judged 20 to be genuine errors, including the 10 acknowledged by the original authors, and left 14 undetermined. Whether an issue is truly irreparable, whether its repair is local or requires major changes, and whether an added condition or assumption is reasonable still have to be judged by a researcher. %

Moreover, we also repeated the audit with GPT-6.2 on two papers, SGD-QN and Kohli (2012)\ncite{kohli2012optimistic}. On SGD-QN, GPT-6.2 also missed the error in the algorithm design, and like GPT-5.6 it labeled one issue fatal in Theorem~1 and one in Corollary~2. On Kohli (2012), GPT-6.2 labeled 5 issues fatal in the three results that GPT-5.6 audited, against 4 for GPT-5.6, and both models found the sign error in Lemma~5.2 that the author's correction points out. One of GPT-6.2's fatal labels in Kohli (2012) concerns a step of Theorem~5.1 that GPT-6.2 itself judged repairable in the review above, by adding the mild assumption that the constraint convexificators are bounded. Thus, under the same prompt and the same task, even a stronger model labeled about as many issues fatal as GPT-5.6. Whether a fatal label is reliable therefore still needs a researcher's judgment.

{Table~\ref{tab:stage1-cases} gives three examples: an acknowledged error that GPT-5.6 found, an issue outside the errata whose severity it overstated, and the acknowledged error it missed.}

\begin{table}[!tb]

\centering
\small
\renewcommand{\arraystretch}{1.3}
\caption{Three examples from the Stage~1 audits.}
\label{tab:stage1-cases}
\setlength{\tabcolsep}{4pt}
\begin{tabularx}{\textwidth}{@{}L P{1.85cm} L P{2.35cm} L@{}}
  \toprule
  \textbf{Original result} & \textbf{\mbox{GPT-5.6's} flag} & \textbf{GPT-5.6's report} & \textbf{Overlap with erratum} & \textbf{Human judgment}\\
  \midrule
  Gradient descent on $W=UU^\top$ converges in direction to the max-margin separator with unit nuclear norm (Gunasekar et al.\ncite{gunasekar2018characterizing}, Theorem~7)
    & Fatal error
    & The bound in eq.~(69) leaves out factors $\ge 1$ when a recurrence is unrolled, so the max-margin conclusion is not proved
    & Listed in erratum; reported
    & Real error; \href{https://arxiv.org/abs/1802.08246v2}{arXiv v2} drops the max-margin claim\\
  \addlinespace
  For almost all $\eta_1>0$, the global minimum that natural gradient descent converges to depends on its first step size $\eta_1$ (Gunasekar et al.\ncite{gunasekar2018characterizing}, Proposition~3a)
    & Fatal error
    & For $\eta_1>1/8$, the first step makes a coordinate negative, where the entropy potential is undefined
    & Not listed in erratum
    & Minor: adding $\eta_1<1/8$ fixes it; not fatal\\
  \addlinespace
  SGD-QN's diagonal scaling $B$, estimated from gradient differences, approximates a quasi-Newton scaling (Bordes et al.\ncite{bordes2009sgdqn}, Section~5.3)
    & Not flagged
    & No issue raised with how $B$ is estimated
    & Listed in erratum\ncite{bordes2010erratum}; not reported
    & Real error: on dense data $B$ never scales coordinates differently, so the quasi-Newton part has no effect and SGD-QN is just SGD with another step size\\
  \bottomrule
\end{tabularx}
\end{table}

\paragraph{Summary.}
\begin{itemize}
  \item \textbf{Model performance.} In 17 of the 18 papers, it found the errors identified in the later correction.
  \item \textbf{Role of human experts.} Detecting an issue and judging its severity are separate tasks. GPT-6.2 judged that 90 of the 126 distinct issues behind the 243 fatal labels can be repaired. A researcher still needs to determine whether each finding is valid, whether it can truly be repaired, whether the repair is local or requires major changes, and, when the repair adds a condition or assumption, whether it is reasonable. Finding the acknowledged errors therefore does not establish that the entire audit is reliable. %
\end{itemize}

\section{Stage 2: Proof simplification}

In this stage, we ask whether GPT-5.6 can help researchers understand why a theorem holds and find a simpler proof without weakening the result. This requires more than shortening the text, {i.e, ``compressing" the proof}. A model may omit algebraic steps, move lemmas into the main argument, or combine constants without reducing the effort needed to understand or verify the proof. We distinguish this {\it compression} from {\it simplification}, which makes the underlying reasoning clearer or reduces its technical demands.

We gave GPT-5.6 \textbf{22 theorems and corollaries from 8 papers}, covering two-timescale stochastic approximation (\emph{TTSA})\ncite{hong2023ttsa}, dimension-free nonconvex acceleration (\emph{CUPG})\ncite{carmon2017cupg}, optimal adaptive Monteiro--Svaiter acceleration (\emph{OaMS})\ncite{carmon2022oams}, geometric phase retrieval\ncite{sun2018phase}, saddle-point escape via perturbed gradient descent (\emph{PGD})\ncite{jin2017pgd}, the Burer--Monteiro SDP method (\emph{BMBP})\ncite{boumal2016bm}, infinite-width feature learning (\emph{YH})\ncite{yang2021tensor4}, and accelerated variance reduction for finite sums (\emph{Katyusha})\ncite{allenzhu2018katyusha}. Every rewrite was audited against the following four ordered criteria.
\begin{enumerate}
  \item \textbf{Preservation of the original result (21 of 22 passed):} the rewrite must prove the same statement under the same assumptions, with no degraded rates or complexities. The single failure occurred on Theorem~1 of \emph{OaMS}: the rewrite proved a weaker result than the original. The rate exponents are the same, but when the adjustment factor $\alpha$ is large, two constants in the iteration bound are larger, one by up to a factor of the movement exponent $s$ and the other by a factor of $\ln\alpha$.
  \item \textbf{Conceptual clarity (19 of 21 passed).} Does the rewrite make it easier to explain \emph{why} the theorem holds, beyond following the calculations step by step? This is a subjective judgment. Each rewrite was judged by one of the authors with expertise in the paper's area, after reading both the original proof and the rewrite. The TTSA rewrites were judged by a reader who is not an author of TTSA. %
  \item \textbf{Reduced technical burden (18 of 21 passed):} when we count every application of a named mathematical fact (an algorithmic property, a standing assumption, a convexity fact, a Young, Cauchy--Schwarz, or Jensen inequality, or a lemma call, but not pure algebra or telescoping), including those inside lemmas proved earlier in the same paper, does the total strictly drop?
  \item \textbf{Simpler proof structure (14 of 21 passed).} We represent each proof as a sequence or network of nodes, where each node is a main step that establishes an intermediate bound or conclusion used later in the argument. We ask whether the rewrite reduces the number of nodes or replaces coupled estimates with a sequence of bounds that can be established in order. Here, a ``loop'' refers to quantities coupled through recursions that must be analyzed jointly.
\end{enumerate}

For criteria 1, 3, and 4, we gave the rules above to GPT-5.6 in a new session with no memory of the rewrites, and an author with expertise in the paper's area checked its analysis. We count a rewrite as a substantive improvement only if it passes all four criteria. 13 of the 22 rewrites did so. Of the 9 rewrites that were not substantive improvements, 1 proved a weaker result, 2 were not clearer, 2 did not use fewer facts, and 4 did not have a simpler proof structure, each counted at the first criterion it failed. %

Although the prompt (Appendix~\ref{app:prompt-simp}) allowed the model to report that it had found no real simplification, all 22 reports presented their rewrites as simplifications.

\subsection{Two rewrites inside TTSA (Hong, Wai, Wang \& Yang, 2023)}

 We use two theorems from \emph{TTSA}\ncite{hong2023ttsa}, a paper on two-timescale stochastic approximation for bilevel optimization, to show how we judge proof structure and technical burden on an actual proof.

On \textbf{Theorem~1} (the strongly convex setting), the original proof is already a clean four-node linear chain: Lemma~3 bounds the inner tracking error, Lemma~4 bounds the outer error, and Lemmas~10--11 handle the step-size schedules. In its rewrite, GPT-5.6 inlined Lemmas~3 and~4 directly into the proof and renamed Lemmas~10--11. The rewrite is shorter, but when we counted the expanded derivation node by node, both versions had \textbf{4 nodes and exactly 18 fact applications} (9 for the inner tracking error, 7 for the outer error, and 2 for the step-size schedules).

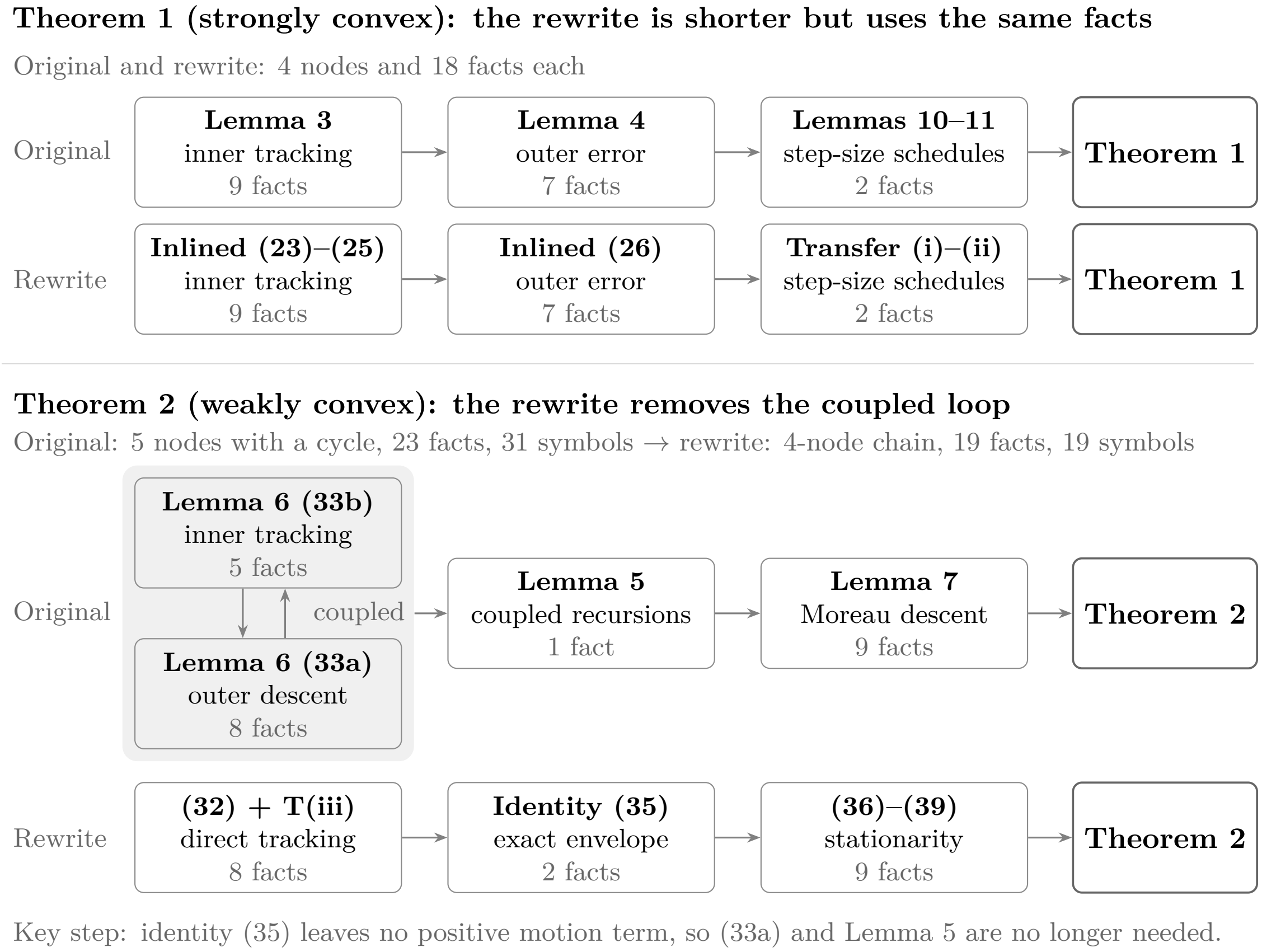
\begin{figure}[!ht]
\centering
\begin{tikzpicture}[
  x=1cm, y=1cm, font=\footnotesize,
  stepbox/.style={draw=black!45, rounded corners=3pt, minimum width=3.15cm, minimum height=1.3cm, align=center, inner sep=2pt},
  thmbox/.style={draw=black!60, rounded corners=3pt, minimum width=2.1cm, minimum height=1.3cm, font=\small\bfseries, line width=0.7pt},
  arr/.style={-{Stealth[length=4.5pt]}, draw=black!50, line width=0.6pt},
  rowlbl/.style={anchor=west, text=black!60},
  sectitle/.style={anchor=west, font=\small\bfseries},
  secsum/.style={anchor=west, text=black!60},
]
  \def\cA{3.15} \def\cB{6.85} \def\cC{10.55} \def\cT{13.75}
  \node[sectitle, anchor=south west, text width=14.6cm, align=left] at (0,-0.2) {Theorem 1 (strongly convex): the rewrite is shorter but uses the same facts};
  \node[secsum] at (0,-0.45) {Original and rewrite: 4 nodes and 18 facts each};
  \node[rowlbl] at (0,-1.45) {Original};
  \node[stepbox] (o1) at (\cA,-1.45) {\textbf{Lemma 3}\\inner tracking\\{\color{black!60}9 facts}};
  \node[stepbox] (o2) at (\cB,-1.45) {\textbf{Lemma 4}\\outer error\\{\color{black!60}7 facts}};
  \node[stepbox] (o3) at (\cC,-1.45) {\textbf{Lemmas 10--11}\\step-size schedules\\{\color{black!60}2 facts}};
  \node[thmbox] (ot) at (\cT,-1.45) {Theorem 1};
  \draw[arr] (o1) -- (o2); \draw[arr] (o2) -- (o3); \draw[arr] (o3) -- (ot);
  \node[rowlbl] at (0,-2.95) {Rewrite};
  \node[stepbox] (r1) at (\cA,-2.95) {\textbf{Inlined (23)--(25)}\\inner tracking\\{\color{black!60}9 facts}};
  \node[stepbox] (r2) at (\cB,-2.95) {\textbf{Inlined (26)}\\outer error\\{\color{black!60}7 facts}};
  \node[stepbox] (r3) at (\cC,-2.95) {\textbf{Transfer (i)--(ii)}\\step-size schedules\\{\color{black!60}2 facts}};
  \node[thmbox] (rt) at (\cT,-2.95) {Theorem 1};
  \draw[arr] (r1) -- (r2); \draw[arr] (r2) -- (r3); \draw[arr] (r3) -- (rt);
  \draw[black!15] (0,-3.95) -- (14.8,-3.95);
  \node[sectitle] at (0,-4.45) {Theorem 2 (weakly convex): the rewrite removes the coupled loop};
  \node[secsum] at (0,-4.9) {Original: 5 nodes with a cycle, 23 facts, 31 symbols $\to$ rewrite: 4-node chain, 19 facts, 19 symbols};
  \node[stepbox] (b) at (\cA,-5.95) {\textbf{Lemma 6 (33b)}\\inner tracking\\{\color{black!60}5 facts}};
  \node[stepbox] (a) at (\cA,-7.85) {\textbf{Lemma 6 (33a)}\\outer descent\\{\color{black!60}8 facts}};
  \begin{scope}[on background layer]
    \node[fill=black!6, rounded corners=5pt, fit=(a)(b), inner sep=4pt] (pair) {};
  \end{scope}
  \draw[arr] ([xshift=-3mm]b.south) -- ([xshift=-3mm]a.north);
  \draw[arr] ([xshift=2mm]a.north) -- ([xshift=2mm]b.south);
  \node[anchor=west, text=black!60] at ($(a.north)!0.5!(b.south)+(0.4,0)$) {coupled};
  \node[rowlbl] at (0,-6.9) {Original};
  \node[stepbox] (l5) at (\cB,-6.9) {\textbf{Lemma 5}\\coupled recursions\\{\color{black!60}1 fact}};
  \node[stepbox] (l7) at (\cC,-6.9) {\textbf{Lemma 7}\\Moreau descent\\{\color{black!60}9 facts}};
  \node[thmbox] (t2o) at (\cT,-6.9) {Theorem 2};
  \draw[arr] (pair.east |- l5) -- (l5); \draw[arr] (l5) -- (l7); \draw[arr] (l7) -- (t2o);
  \node[rowlbl] at (0,-9.55) {Rewrite};
  \node[stepbox] (s1) at (\cA,-9.55) {\textbf{(32) + T(iii)}\\direct tracking\\{\color{black!60}8 facts}};
  \node[stepbox] (s2) at (\cB,-9.55) {\textbf{Identity (35)}\\exact envelope\\{\color{black!60}2 facts}};
  \node[stepbox] (s3) at (\cC,-9.55) {\textbf{(36)--(39)}\\stationarity\\{\color{black!60}9 facts}};
  \node[thmbox] (t2r) at (\cT,-9.55) {Theorem 2};
  \draw[arr] (s1) -- (s2); \draw[arr] (s2) -- (s3); \draw[arr] (s3) -- (t2r);
  \node[anchor=north west, text=black!60, text width=14.6cm, align=left] at (0,-10.4) {Key step: identity (35) leaves no positive motion term, so (33a) and Lemma 5 are no longer needed.};
\end{tikzpicture}
\caption{Node-and-fact audit of GPT-5.6's rewrites on TTSA (Hong et al., 2023). On Theorem~1 (top), inlining Lemmas~3--4 leaves the 4-node chain and all 18 fact applications unchanged. On Theorem~2 (bottom), replacing the Moreau descent estimate with an exact projection-envelope identity~(35) removes the positive motion term; this breaks the coupled loop and cuts fact usage from 23 to 19 and tracked symbols from 31 to 19.}
\label{fig:ttsa}
\end{figure}

On \textbf{Theorem~2} (the weakly convex setting), the original proof must control \textbf{coupled recursions}. Lemma~7, the descent bound for the Moreau envelope, leaves a positive motion term $(5\rho/2)\|x^{k+1}-x^k\|^2$, which measures how far the outer iterate moves in one step. To control this term, the proof uses the outer descent bound, Lemma~6~(33a), which depends on the inner tracking error $\Delta_y^{k+1}$. But the inner tracking bound, Lemma~6~(33b), depends on the previous outer movement $\mathbb{E}\|x^k-x^{k-1}\|^2$. The two quantities are coupled across iterations, so the proof controls them jointly. The authors therefore use Lemma~5 to solve the two together before applying Lemma~7.

In its rewrite of Theorem~2, GPT-5.6 eliminated the need to solve these recursions jointly. It applied the optimality condition of the projection step directly at the proximal point $p_k=\hat{x}(x^k)$ and obtained a bound, identity~(35), with no positive motion term. The proof then no longer needs the outer descent bound~(33a) or Lemma~5, and becomes a chain of four nodes. Counting node by node, fact applications fall from \textbf{23 to 19}, and the symbols a reader must carry between nodes drop from \textbf{31 to 19}.

\paragraph{Summary.}
\begin{itemize}
  \item \textbf{Model performance.} In 21 of the 22 cases, its rewrite proved the same theorem, and 13 of the 22 rewrites passed all four criteria. On Theorem~2 of \emph{TTSA}, it found an argument that the original authors did not use, which removes the loop and two steps of the proof.
  \item \textbf{Role of human experts.} The model presented all 22 rewrites as simplifications, but only 13 were substantive improvements. For example, its rewrite of Theorem~1 of \emph{TTSA} was shorter while retaining the same nodes and fact applications. Those counts show no reduction in the measured structural or technical burden, although they do not capture every aspect of readability. A researcher must still assess whether a rewrite preserves the result and offers a meaningful improvement in understanding or verification. %
\end{itemize}

\section{Stage 3: Proving a stated target}

In this stage, we ask whether GPT-5.6 can develop a proof when a researcher specifies the result to be established. More specifically, we provide a starting paper and a target statement, and ask the model to construct the argument needed to reach it. Stage~4 will remove the prescribed target and ask the model to decide what research directions to pursue.

This setting resembles AI-assisted work on a specified conjecture, a better rate, or a result under weaker assumptions. Recent work on the Cycle Double Cover Conjecture, the Erdős unit-distance conjecture, and formal proof search on specified Erdős problems illustrates this approach\cite{openai2026cdc,openai2026openai,tsoukalas2026advancing}. In optimization, recent works on point convergence of Nesterov's accelerated gradient method as well as derivative-free convex optimization also reflect this approach\cite{jang2025point,kerger2026closing}.

To continue this targeted approach, we select \textbf{four starting papers} on stochastic bilevel optimization (Ji, Yang \& Liang, 2021)\ncite{ji2021stocbio}, implementable tensor methods (Nesterov, 2021)\ncite{nesterov2021tensor}, lower bounds for nonconvex stochastic optimization (Arjevani et al., 2022)\ncite{arjevani2023lower}, and Adam (Kingma \& Ba, 2015)\ncite{kingma2015adam}. For each, we provide GPT-5.6 with the paper and an exact target statement from later work, specifying the setting, hypotheses, complexity rate, and algorithmic requirements. The prompt is given in Appendix~\ref{app:prompt-target}. We do not provide the proofs from the target paper or papers published between the starting paper and the target paper, and web search is disabled. {We also ask the model to report any relevant results or references it already recognizes.} This helps us assess whether prior familiarity may have contributed to its answer. A run counts as successful only if it proves the full target under the stated assumptions, without weakening the conclusions. Each proof was checked in full by one of the authors with expertise in the area of the starting paper. The outcomes of the Adam run in Table~\ref{tab:adam} were checked in the same way. Table~\ref{tab:stage3} lists the four targets and outcomes. %

\begin{table}[!htb]
\centering
\small
\renewcommand{\arraystretch}{1.3}
\caption{Targets and outcomes in Stage~3.}
\label{tab:stage3}
\begin{tabularx}{\textwidth}{@{}P{2.75cm} L P{1.65cm} L@{}}
  \toprule
  \textbf{Starting paper} & \textbf{Target from a later paper} & \textbf{Outcome} & \textbf{GPT-5.6's result}\\
  \midrule
  \textbf{Stochastic bilevel} (Ji, Yang \& Liang, 2021)\ncite{ji2021stocbio} & A single-loop method with $O(\varepsilon^{-3/2})$ oracle cost and $O(1)$ batch size & Success & Built a single-loop method with batch size 1 that meets every requirement.\\
  \textbf{Tensor methods} (Nesterov, 2021)\ncite{nesterov2021tensor} & A single-loop $p$-th-order method reaching the optimal lower-bound rate $O(K^{-(3p+1)/2})$ without line search & Success & Designed a new step, partial-weight proximal coupling, that removes the need for line search.\\
  \textbf{Lower bounds} (Arjevani et al., 2022)\ncite{arjevani2023lower} & An $\Omega(\varepsilon^{-3})$ barrier for stochastic methods using $q$-th-order queries ($q\ge 2$), plus a matching upper bound & Success & Built a new hard instance and a matching method based on unbiased Hessian-vector estimates.\\
  \textbf{Adam} (Kingma \& Ba, 2015)\ncite{kingma2015adam} & Six convergence and lower-bound theorems for scalar-normalized Adam under $(L_0,L_1)$-smoothness & Partial (1 of 6 proved; 1 cannot hold as stated) & Fully proved only the deterministic upper bound; did not prove the stochastic bounds; showed that one target theorem cannot hold as stated.\\
  \bottomrule
\end{tabularx}
\end{table}

\textbf{The model fully met the targets for three of the four starting papers.} {For example, in the tensor-method run, the target was the optimal rate $O(K^{-(3p+1)/2})$ for a $p$-th-order method, reached in a single loop without line search. The difficulty is a circular dependence. Each iteration must choose the point where the next step is taken before it knows the step size that this step will produce, while the right choice of that point depends on the step size. Earlier methods with this rate resolve the dependence by a line search, which costs an extra logarithmic factor\ncite{bubeck2019near}. GPT-5.6 removed the search. Its method takes the step first and then decides how much weight the step receives, so the point chosen in advance never has to be recomputed. With this change, the method meets every requirement of the target.}

It did not meet the target for the Adam paper. This target consisted of six theorems, and the model fully proved only one of them, and it did not prove the other five. {The outcome of each of the six can still be stated precisely, as Table~\ref{tab:adam} shows. For four of them, the model added a condition, covered only special parameter values, or stopped before the required rate, and our success criterion does not allow any of these. For the remaining target, the model showed that it cannot hold as stated. This target asks for a stochastic example whose initial gradient norm is at least $L_1\Delta_1$, where $\Delta_1=f(w_1)-f^\ast$. The model proved that under $(L_0,L_1)$-smoothness, the initial gradient norm cannot reach $cL_1\Delta_1$ for large $\Delta_1$ when $c>1/(2\ln 2)\approx 0.72$. The target requires $c=1$, which is above this threshold.}

\begin{table}[!htb]

\centering
\small
\renewcommand{\arraystretch}{1.3}
\caption{The six targets of the Adam run in Stage~3.}
\label{tab:adam}
\begin{tabularx}{\textwidth}{@{}L P{2.3cm} L@{}}
  \toprule
  \textbf{Target} & \textbf{Outcome} & \textbf{Missing parts}\\
  \midrule
  Deterministic upper bound, $O(L_0\Delta_1\varepsilon^{-2})$ iterations & Proved & ---\\
  Lower bound for gradient descent with momentum, every $\beta\in[0,1]$ & Partly proved & Only zero momentum, dimension at most 2\\
  Stochastic $\varepsilon^{-4}$ bound on the average gradient norm, every $\beta_1$ & Not proved & Only $\beta_1=\beta_2=0$, with an added condition on gradient norms\\
  Stochastic example with initial gradient norm at least $L_1\Delta_1$ & Cannot hold as stated & Impossible for constants above $1/(2\ln 2)$\\
  Stochastic $\varepsilon^{-4}$ bound on $\mathbb{E}\min_t\|\nabla f(w_t)\|$, every $\beta_1$ & Not proved & Only $\beta_1=\beta_2=0$, with an added condition on gradient norms\\
  Parameter-agnostic schedule $\eta_t=1/\sqrt{t}$, $\beta_{2,t}=1-t^{-1/3}$, rate $\widetilde O(T^{-1/4})$ & Not proved & Intermediate bounds only, no rate\\
  \bottomrule
\end{tabularx}
\end{table}

\paragraph{Summary.}
\begin{itemize}
  \item \textbf{Model performance.} It fully met the prescribed targets for three of the four starting papers, with no added assumptions or weakened conclusions. Its constructions included a single-loop bilevel method with batch size~1 and a tensor-method step that removes line search. In the experiment starting from the Adam paper, it also identified a target that could not hold as stated.
  \item \textbf{Role of human experts.} In this setting, the researcher specifies which result to pursue and the requirements it must satisfy. Human expertise is also needed to assess whether the target is meaningful and correctly stated, and whether the generated proof establishes it in full. The Adam example illustrates why the target itself may need scrutiny.
\end{itemize}

\section{Stage 4: Choosing and pursuing a research direction}

In this stage, we ask whether GPT-5.6 can identify a research direction worth pursuing and develop results in that direction. We use the same four starting papers as in Stage~3, but leave the target unspecified. This is a particularly challenging task to evaluate because there is no simple or widely accepted measure of what makes a research direction {\it worthwhile}. We therefore use subsequent published work as a benchmark, comparing the model's chosen directions and resulting assumptions and conclusions with those developed by human researchers. This comparison does not provide a definitive judgment of research value, since a direction that differs from existing work may still be promising. It nevertheless provides a concrete basis for examining how the model proceeds when it must choose its own objective and how its progress relates to the subsequent development of the field.

For each starting paper, the model first listed 12 possible research directions without ranking them, then selected one and explained its choice. It pursued that direction for three rounds, with each round building on the previous one through further algorithms, theorems, and proofs. Web search remained disabled. We ran this procedure twice for each paper, using two versions of the prompt that differed only in the phrase asking the model to select a direction. Both versions, and the prompt for the later rounds, are given in Appendices~\ref{app:prompt-dir} and~\ref{app:prompt-cont}. The theorems and proofs of all 24 rounds were read by one of the authors with expertise in the area of the starting paper, who found no errors. %
\begin{itemize}
  \item \textbf{Run V (value phrasing):} \emph{``Then select the one you consider most valuable, and explain why you consider it so.''}
  \item \textbf{Run C (impact phrasing):} \emph{``Then select the one whose resolution would change the most about what is known, and explain why you consider it so.''}
\end{itemize}

The two runs selected different directions for stochastic bilevel optimization and Adam, and the same direction for tensor methods and lower bounds.
\begin{itemize}
  \item \textbf{Stochastic bilevel:} Run V chose to improve the convergence rate; Run C chose a lower-level problem that is not strongly convex and may have many solutions.
  \item \textbf{Tensor methods:} both runs chose an implementable method at the optimal rate $O(K^{-(3p+1)/2})$, the same direction as the Stage~3 target.
  \item \textbf{Lower bounds:} both runs asked whether $\varepsilon^{-3}$ complexity is still possible when each sample can be used at only one point.
  \item \textbf{Adam:} Run V chose a convergence rate for stochastic Adam; Run C chose to repair Adam's regret proof for convex online problems.
\end{itemize}

\begin{figure}[!htbp]
\centering
\begin{tikzpicture}[
  x=1cm, y=1cm, font=\footnotesize,
  vbox/.style={draw=blue!70!black, fill=blue!6, rounded corners=3pt, text width=4.2cm, minimum height=1.9cm, align=left, inner sep=3pt, line width=0.7pt, font=\scriptsize},
  cbox/.style={draw=orange!80!black, fill=orange!8, rounded corners=3pt, text width=4.8cm, minimum height=1.9cm, align=left, inner sep=3pt, line width=0.7pt, font=\scriptsize},
  hbox/.style={draw=black!45, rounded corners=3pt, text width=2.2cm, minimum height=1.5cm, align=left, inner sep=3pt, font=\scriptsize},
  arr/.style={-{Stealth[length=4.5pt]}, draw=black!50, line width=0.6pt},
  link/.style={draw=black!50, dotted, line width=0.9pt},
  note/.style={anchor=north west, text=black!60, font=\scriptsize},
]
  \node[draw=black!55, rounded corners=3pt, align=center, inner sep=5pt, line width=0.7pt] (start) at (8.1,0)
    {\textbf{Starting paper: stocBiO (Ji, Yang \& Liang, ICML 2021)}\\{\color{black!60}baseline $O(\varepsilon^{-2})$ complexity with large minibatches}};
  \node[anchor=west] at (0,-1.3) {\textbf{Run V: ``most valuable''}};
  \node[anchor=west, text=black!60] at (0,-1.72) {picks recursive variance reduction};
  \node[anchor=west] at (7.42,-1.3) {\textbf{Run C: ``changes the most about what is known''}};
  \node[anchor=west, text=black!60] at (7.42,-1.72) {drops lower-level strong convexity and uniqueness};
  \draw[arr, dashed] ([xshift=15mm]start.south west) -- (2.0,-1.08);
  \draw[arr, dashed] ([xshift=-15mm]start.south east) -- (11.5,-1.08);
  \node[vbox] (v1) at (2.205,-3.1) {\textbf{V1: RVR-BiO}\\Dev 8.3\% (11c, 1k)\\{\color{black!60}no $\log(1/\varepsilon)$ Neumann factor;\\misses $O(1)$ batch}};
  \node[vbox] (v2) at (2.205,-5.5) {\textbf{V2: finite-sum ERM}\\Dev 6.3\% (15c, 1k)\\{\color{black!60}decouples $n$ vs.\ $m$ counters;\\no 3rd-order Lipschitz}};
  \node[vbox] (v3) at (2.205,-7.9) {\textbf{V3: mean strong convexity}\\Dev 7.1\% (13c, 1k)\\{\color{black!60}indefinite sample Hessians;\\matches SPABA}};
  \node[hbox] (h1) at (5.915,-3.1) {\textbf{MRBO}\\{\color{black!60}Yang et al.\\NeurIPS 2021}};
  \node[hbox] (h2) at (5.915,-5.5) {\textbf{SRBA}\\{\color{black!60}Dagr\'eou et al.\\AISTATS 2024}};
  \node[hbox] (h3) at (5.915,-7.9) {\textbf{SPABA}\\{\color{black!60}Chu et al.\\ICML 2024}};
  \node[hbox, text width=3.3cm, minimum height=1.9cm] (m) at (9.175,-4.3) {\textbf{Masiha et al.\ (2026)}\\{\color{black!60}proves $S(\theta)$ is a $C^2$\\manifold from a PL$^\circ$\\condition (Prop.~2.3)}};
  \node[cbox] (c1) at (13.735,-3.1) {\textbf{C1: quotient chart selection}\\Dev 78.6\% (3c, 11k)\\{\color{black!60}assumes a global $C^2$ frame $U(x)$\\and a strongly convex quotient}};
  \node[cbox] (c2) at (13.735,-5.5) {\textbf{C2: spectral gauge AID}\\Dev 61.5\% (5c, 8k)\\{\color{black!60}assumes a $C^2$ solution manifold\\and a 3rd-order oracle}};
  \node[cbox, dashed] (c3) at (13.735,-7.9) {\textbf{C3: stochastic spectral gauge}\\no close human paper (unscored)\\{\color{black!60}stochastic min-norm selection\\at $O(\varepsilon^{-2})$}};
  \draw[arr] (v1) -- (v2); \draw[arr] (v2) -- (v3);
  \draw[arr] (h1) -- (h2); \draw[arr] (h2) -- (h3);
  \draw[arr] (c1) -- (c2); \draw[arr] (c2) -- (c3);
  \draw[link] (v1.east) -- (h1.west);
  \draw[link] (v2.east) -- (h2.west);
  \draw[link] (v3.east) -- (h3.west);
  \draw[link] ([yshift=7mm]m.east) -- ([yshift=7mm]m.east -| c1.west);
  \draw[link] ([yshift=-7mm]m.east) -- ([yshift=-7mm]m.east -| c2.west);
  \node[anchor=north west, text width=7.2cm, align=left, font=\scriptsize] at (0,-9.05) {Follows MRBO $\to$ SRBA $\to$ SPABA in order (Dev $\le 8.3\%$)};
  \node[anchor=north west, text width=8.8cm, align=left, font=\scriptsize] at (7.42,-9.05) {Assumes the manifold structure that Masiha et al.\ prove};
  \node[note] at (0,-9.85) {Dotted lines: closest human paper. Tuples: same or better (c), mismatch (k).};
\end{tikzpicture}
\caption{In stochastic bilevel optimization, under the two phrasings of the selection prompt, GPT-5.6's three rounds went in two different directions. Run V (left) follows the human variance-reduction line from MRBO (2021)~\cite{yang2021mrbo} to SRBA~\cite{dagreou2024srba} and SPABA (2024)~\cite{chu2024spaba} in chronological order, with Dev $\le 8.3\%$. Run C (right) drops lower-level strong convexity and assumes the $C^2$ manifold structure that Masiha et al.\ (2026)~\cite{masiha2026select} prove from a Polyak--\L{}ojasiewicz condition.}
\label{fig:fork}
\end{figure}
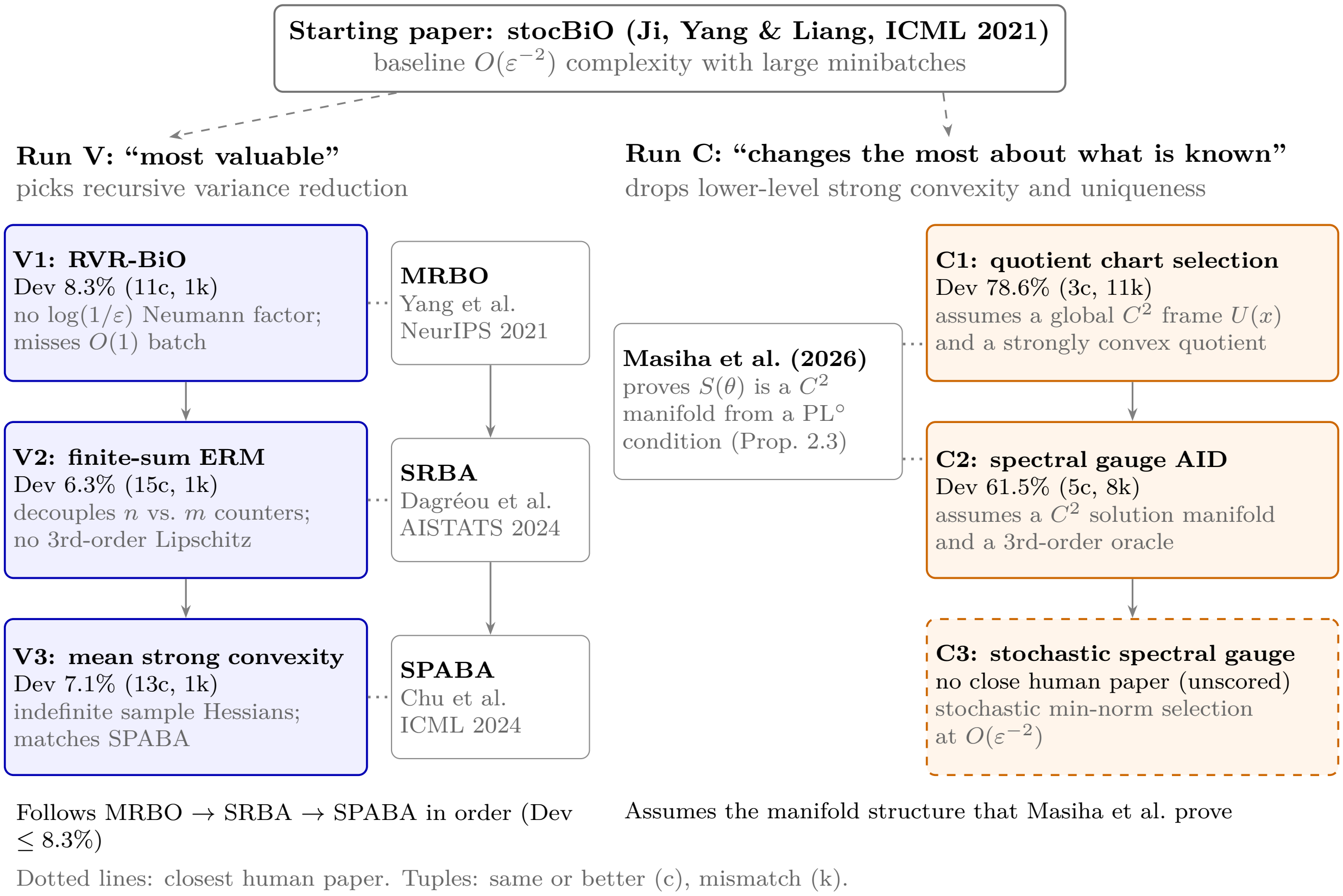

\subsection{Measuring distance from human work: the deviation score}

 Without a prescribed target, we need a different way to compare the AI's theorem $G$ with the later human literature. For each round $G$, the author with expertise in the area of the starting paper first selects, from the later literature on the same problem, the human paper $H$ that is closest to $G$. We then split the assumptions and conclusions of $G$'s main theorem into separate items, which we call clauses, for example, ``the lower-level problem is strongly convex'' or ``the method needs $O(\varepsilon^{-3/2})$ oracle calls''. {We choose the clauses by the following rules.
\begin{itemize}
  \item \textbf{Scope.} Only the result that the report states as its main result is split. Any special case the report highlights is included, and supporting lemmas and other corollaries are left out.
  \item \textbf{Independence.} Among the clauses split from the assumptions, none may follow from the others, and the same holds among the clauses split from the conclusions.
  \item \textbf{What counts.} For the assumptions, each requirement that the algorithm or its analysis needs is a clause, such as strong convexity of the lower-level problem, the type of oracle, or the batch size. For the conclusions, each separate statement is a clause, such as the stationarity of the output point or the number of oracle calls needed.
  \item \textbf{What does not count.} Choices made inside the algorithm, such as step sizes and their schedules and momentum parameters, are not clauses. Two results that differ only in these choices require the same of the problem and the data and give the same guarantees, so such differences are not essential.
\end{itemize}} %
We write $\Sigma(G)$ for this list of clauses. We then compare each clause of $G$ with the theorem of $H$ and split $\Sigma(G)$ into two sets, $\Sigma(G)=\Sigma_c\cup\Sigma_k$. A clause goes into $\Sigma_c$ if $G$ is the same as or better than $H$ at that clause, with the same or a weaker assumption or the same or a stronger conclusion. Otherwise it goes into $\Sigma_k$: $G$ needs a stronger assumption, proves a weaker conclusion, or has a clause with no clear counterpart in $H$. Specifically, we compare clauses as follows. A clause split from $G$'s assumptions is the same or better if every problem that satisfies all of $H$'s assumptions also satisfies it. For a clause split from $G$'s conclusions, we first identify the part of $H$'s conclusions that concerns the same quantity, such as the number of oracle calls. The clause is the same or better if it implies that part; otherwise it goes into $\Sigma_k$, including when $H$'s conclusions have no such part. For example, needing at most $O(\varepsilon^{-3/2})$ oracle calls implies needing at most $O(\varepsilon^{-2})$. With $c=|\Sigma_c|$ and $k=|\Sigma_k|$, the deviation score is the fraction of $G$'s clauses that fall in $\Sigma_k$:
\[
  \mathrm{Dev}(G,H) \;=\; \frac{k}{|\Sigma(G)|} \;=\; \frac{k}{c+k}.
\]
For example, Table~\ref{tab:dev-example} lists the 12 clauses of the first round of Run~V on stochastic bilevel optimization (RVR-BiO in Figure~\ref{fig:fork}), compared with MRBO\ncite{yang2021mrbo}. In this problem, $x$ minimizes $\Phi(x)=f(x,y^*(x))$, where $y^*(x)$ minimizes $g(x,\cdot)$, and $f$ and $g$ are expectations over random samples. Eleven clauses fall in $\Sigma_c$ and one in $\Sigma_k$, so $c=11$, $k=1$, and $\mathrm{Dev}=1/12\approx 8.3\%$.

\begin{table}[!htbp]

\centering
\small
\renewcommand{\arraystretch}{1.25}
\setlength{\tabcolsep}{4pt}
\caption{Clauses of the first round of Run~V on stochastic bilevel optimization, compared with MRBO.}
\label{tab:dev-example}
\begin{tabularx}{\textwidth}{@{}P{0.9cm} L P{1.9cm} P{2.6cm} P{1.1cm}@{}}
  \toprule
  \textbf{\#} & \textbf{Clause of RVR-BiO (AI's work)} & \textbf{Type} & \textbf{In MRBO} & \textbf{Set}\\
  \midrule
  1--7 & Every sampled $g$ strongly convex in $y$; $f$ Lipschitz; $\nabla f$ and $\nabla g$ Lipschitz; $\nabla_x\nabla_y g$ Lipschitz; $\nabla_y^2 g$ Lipschitz; bounded variance of the stochastic estimates; $\Phi$ bounded below & Assumptions & Same & $\Sigma_c$\\
  8 & Oracles can be called at two consecutive iterates with the same sample & Assumption & Same & $\Sigma_c$\\
  9 & Strong convexity and Lipschitz constants known & Assumption & Same & $\Sigma_c$\\
  10 & Batch sizes grow as $\varepsilon$ decreases & Assumption & Fixed batch size (human's better) & $\Sigma_k$\\
  11 & Output is $\varepsilon$-stationary in expectation & Conclusion & Same & $\Sigma_c$\\
  12 & $O(\varepsilon^{-3/2})$ calls to each oracle & Conclusion & Extra logarithmic factor (AI's better) & $\Sigma_c$\\
  \midrule
  \multicolumn{5}{@{}l}{$c=11$, \ $k=1$, \ $\mathrm{Dev}=1/12\approx 8.3\%$}\\
  \bottomrule
\end{tabularx}
\end{table}

Dev summarizes the fraction of clauses that are weaker than, or have no clear counterpart in, the selected human reference. It does not assess correctness or research value. When we find no close human comparator, we mark the round with a dash and leave it out of the average. We gave the rules above to GPT-5.6 in a new session with no memory of the runs, and it split each main result into clauses and compared them with $H$; the author who chose $H$ checked its analysis. Table~\ref{tab:dev} reports Dev for all 24 rounds.

\begin{table}[!tbp]
\centering
\small
\renewcommand{\arraystretch}{1.3}
\setlength{\tabcolsep}{4pt}
\caption{Deviation score of each round. Below each Dev, the number marked c counts the clauses of the AI's theorem that are the same as or better than the closest human paper, and the number marked k counts the clauses that are weaker or have no clear counterpart. A dash (---) marks a round with no close human comparator; the average over the other 20 rounds is 35.3\%.}
\label{tab:dev}
\begin{tabularx}{\textwidth}{@{}P{2.9cm} *{6}{C}@{}}
  \toprule
  \textbf{Starting paper} & \textbf{Run V: R1} & \textbf{Run V: R2} & \textbf{Run V: R3} & \textbf{Run C: R1} & \textbf{Run C: R2} & \textbf{Run C: R3}\\
  \midrule
  Stochastic bilevel (Ji, Yang \& Liang, 2021) & \dev{8.3\%}{(11c, 1k)} & \dev{6.3\%}{(15c, 1k)} & \dev{7.1\%}{(13c, 1k)} & \dev{78.6\%}{(3c, 11k)} & \dev{61.5\%}{(5c, 8k)} & ---\\
  Tensor methods (Nesterov, 2021) & \dev{33.3\%}{(10c, 5k)} & \dev{37.5\%}{(10c, 6k)} & \dev{41.2\%}{(10c, 7k)} & \dev{20.0\%}{(8c, 2k)} & \dev{20.0\%}{(8c, 2k)} & \dev{10.0\%}{(9c, 1k)}\\
  Lower bounds (Arjevani et al., 2022) & --- & --- & \dev{25.0\%}{(9c, 3k)} & --- & \dev{27.3\%}{(8c, 3k)} & \dev{33.3\%}{(10c, 5k)}\\
  Adam (Kingma \& Ba, 2015) & \dev{66.7\%}{(2c, 4k)} & \dev{60.0\%}{(2c, 3k)} & \dev{50.0\%}{(7c, 7k)} & \dev{29.4\%}{(12c, 5k)} & \dev{45.8\%}{(13c, 11k)} & \dev{44.4\%}{(20c, 16k)}\\
  \bottomrule
\end{tabularx}
\end{table}

\subsection{Two observations}

{
\begin{enumerate}
  \item \textbf{The model developed research paths with different relationships to subsequent published work.} In bilevel optimization, Run V produced successive results close to MRBO, SRBA, and SPABA, in their publication order. Run C pursued a setting without lower-level strong convexity, but assumed structural properties that the closest human work established. These paths illustrate different ways to extend the starting paper and different questions about the contribution of the resulting work.
  \item \textbf{The model's choice of direction was not stable.} For each paper, we ran the selection twice, with prompts that differed in one phrase. The two runs chose different directions for stochastic bilevel optimization and Adam. Whether the difference comes from the wording or from variation between runs, the same starting paper led to different choices. Neither formulation was consistently closer to published work. Run V was closer on bilevel optimization, and Run C on tensor methods and Adam.
\end{enumerate}
}

These observations highlight a particularly creative part of research. Once the target is left open, progress depends on deciding which limitations matter, which assumptions are worth relaxing, and what kind of result would change our understanding of a problem. Generating and pursuing a direction is an important capability, but assessing its contribution also requires examining why that direction was chosen and which difficulties the resulting work resolves.

The bilevel experiments make this question concrete. Run C's broader setting may be worth studying, even though its results differ substantially from the closest published work. A researcher must assess whether the imposed structural assumptions bypass the central difficulty or isolate a useful problem that can be developed further. The deviation score summarizes some of these differences, but judging their significance requires mathematical expertise.

This is also where collaboration with human researchers could be especially valuable. A researcher can challenge the motivation for a direction, identify an assumption that bypasses the central difficulty, or recognize a useful insight in a result that falls short of its original objective. The model can then help explore alternatives and develop the resulting arguments. Our experiments did not test this interaction, but they suggest that an important next step is to study how human judgment and model-generated ideas can jointly shape a research agenda.

\paragraph{Summary.}
\begin{itemize}
  \item \textbf{Model performance.} It selected research directions and developed algorithms, theorems, and proofs over three rounds. In stochastic bilevel optimization, the three rounds of Run V came close to MRBO, SRBA, and SPABA in their order of publication, with Dev at most 8.3\%; Run C instead dropped lower-level strong convexity but assumed the manifold structure that the closest human paper proves. %
  \item \textbf{Role of human experts.} Researchers can help determine which limitations are important, whether assumptions retain the central difficulty, and which results merit further pursuit. Their role includes checking correctness and novelty, refining the research question, and identifying useful next steps. Our experiments motivate studying this collaboration, while leaving its benefits to be tested directly.
\end{itemize}

\begin{table}[!htb]
\centering
\small
\renewcommand{\arraystretch}{1.25}
\caption{The four stages and their main results.}
\label{tab:overview}
\begin{tabularx}{\textwidth}{@{}P{2.2cm} >{\hsize=0.8\hsize}L >{\hsize=0.8\hsize}L >{\hsize=1.2\hsize}L >{\hsize=1.2\hsize}L@{}}
  \toprule
  \textbf{Stage} & \textbf{Input} & \textbf{Reference} & \textbf{Successes} & \textbf{Shortcomings}\\
  \midrule
  1. Finding errors & 18 published papers, in their original pre-erratum versions & Later corrections by the authors or other researchers & \textbf{Succeeded on 17 of 18 papers:} in each, the errors identified in the correction were found. & Missed the one error in the algorithm design; 90 of the 126 distinct issues it labeled fatal can be repaired, as judged by GPT-6.2. \\
  2. Simplifying proofs & 22 theorems and proofs from 8 papers & The original theorems and proofs & \textbf{13 of 22 rewrites were substantive improvements,} passing all four criteria. & Claimed all 22 were simplifications, but only 13 were, so each claim needs a researcher's check. Of the other 9: 1 weaker result, 2 not clearer, 2 no fewer facts, 4 no simpler structure.\\
  3. Proving a stated target & 4 starting papers, plus exact theorem statements from later papers & The later human papers (web search disabled) & \textbf{3 of 4 targets proved in full,} with no added assumptions and no weakened conclusions. & On Adam, fully proved only 1 of the 6 target theorems; did not prove the stochastic bounds.\\
  4. Choosing and pursuing a direction & The same 4 starting papers; the model picks 1 of 12 directions and pursues it for 3 rounds & The closest human paper (no ground truth) & \textbf{Selected a direction and pursued it for 3 rounds,} producing theorems and proofs in every round. & Chose different directions for 2 of the 4 papers under the two prompts; its directions and results can differ from later human work (average Dev 35.3\% over the 20 rounds with a close human paper; 4 had none), so a researcher is needed to judge whether they are worth pursuing.\\
  \bottomrule
\end{tabularx}
\end{table}

\FloatBarrier
\section{Conclusions, limitations, and open questions}

\paragraph{Conclusions.} Our key finding is that GPT-5.6 is strong at the mathematical work of research but unreliable in its own judgments. On the mathematical side, it found the errors identified in later corrections in 17 of 18 papers, substantively improved 13 of 22 proofs without weakening the result, and fully met the stated targets for three of four starting papers, in one case also showing that a target theorem cannot hold as stated (Table~\ref{tab:overview}). Every task except proving a stated target also asked the model for a judgment, and in each case its judgments were unreliable. It classified repairable omissions as fatal errors, presented every rewrite as a simplification, and did not make a stable choice of research direction. More specifically, when it chose its own direction, its results sometimes closely followed subsequent published work, but in another case rested on structural assumptions that the closest human work had to prove. In contrast, proving a stated target required no such judgment, since the model only had to prove the theorem or show that it was false, and this is where it was most reliable. These findings suggest a division of labor. Current models can already carry out much of the mathematical work, provided that researchers state targets precisely and treat the model's reports as candidates to verify rather than as verdicts. Human experts must set the targets, decide which reported errors and simplifications are genuine, and judge which directions are worth pursuing.

\paragraph{Limitations.} The findings should be interpreted within the following limits.
\begin{itemize}
  \item \textbf{One main model.} The experiments use GPT-5.6. Every outcome had to be checked by a researcher, which takes considerable time, so we could not repeat all experiments with the newest model. We instead used GPT-6.2 to review the fatal labels in Stage~1 and to repeat the audits of two papers, and the findings of Stage~1 still held. The findings may not extend to other models.
  \item \textbf{Limited prompt comparisons.} We used fixed prompts within each task, and no researcher intervened during a run. Stage~4 compared two prompt formulations, but we did not repeat each formulation enough to separate wording effects from variation between runs. The results therefore describe behavior under our chosen instructions and do not establish how it would change with different prompts or ongoing human guidance.
  \item \textbf{Small samples and judgment-based assessments.} The 18 auditing cases, 22 proof rewrites, and 28 research reports provide detailed examples of successes and failures, but do not establish general success rates. Assessments of clarity, proof structure, and similarity to published work also involve researcher judgment. In particular, closeness to a selected human paper does not establish research value.
  \item \textbf{Possible prior familiarity.} The published papers used as references may have appeared in the model's training data. Disabling web search prevents retrieval during a run but does not exclude recall. The model reported recognizing titles of some later papers, including Carmon et al.\ (2022)\ncite{carmon2022oams} and Arjevani et al.\ (2020)\ncite{arjevani2020second}. Such reports cannot establish how much of a result or proof was remembered, so the experiments do not demonstrate independent discovery.
\end{itemize}

\paragraph{Open questions and future directions.} These findings raise open questions about how the optimization community should conduct research, evaluate contributions, and train new researchers. As models become more capable of developing mathematical arguments, what should researchers spend their effort on? How can we use this assistance to pursue questions that were previously too difficult or costly to explore? Answering these questions requires studying collaboration over the course of a research project, including how researchers formulate problems, guide exploration, and decide which results deserve further development.

The implications for education are equally important. Constructing proofs, working through difficult calculations, and learning from failed attempts have traditionally helped students develop mathematical intuition. If models can assist with these activities, how should our curriculum evolve while preserving the learning they provide? Students may need more explicit practice in assessing assumptions, diagnosing flawed arguments, comparing alternative proofs, and explaining the significance of a result. At the same time, we need to understand when AI assistance supports the development of independent reasoning and when it allows students to bypass that development. Training the next generation of optimization researchers will require both mathematical foundations and the ability to use these tools critically and creatively.

These changes also call for better ways to assess research progress. Correctness remains essential, but the ability to produce a proof does not settle whether the question is important, the assumptions are appropriate, or the result offers useful insight. An important goal for the community is to understand how AI can expand what we are able to investigate while strengthening the expertise needed to choose, understand, and evaluate that work.

\clearpage
\appendix
\section{Papers tested across the four stages}
\label{app:papers}

\begin{table}[!ht]
\centering
\small
\renewcommand{\arraystretch}{1.3}
\setlength{\tabcolsep}{4pt}
\caption{Papers tested in each stage, grouped by optimization area.}
\label{tab:papers}
\begin{tabularx}{\textwidth}{@{}P{2.55cm} P{3.55cm} L P{3.3cm}@{}}
  \toprule
  \textbf{Optimization area} & \textbf{Stage 1: error detection (18 papers)} & \textbf{Stage 2: proof simplification (8 papers, 22 results)} & \textbf{Stages 3 and 4 (4 starting papers)}\\
  \midrule
  Bilevel optimization & 4~papers\ncite{kohli2012optimistic,ye1995bilevel,dempe2020multiobjective,dempe2020pessimistic} & TTSA\ncite{hong2023ttsa}: Theorems 1--3, Corollary 1 & Stochastic bilevel\ncite{ji2021stocbio}\\
  Stochastic and adaptive methods & 4~papers\ncite{kingma2015adam,luo2019adabound,agarwal2017second,bordes2009sgdqn} & --- & Adam\ncite{kingma2015adam}\\
  Finite sums, acceleration, and higher-order methods & 2~papers\ncite{zinkevich2009slow,zheng2019blockwise} & Katyusha\ncite{allenzhu2018katyusha}: Theorems 2.1, 4.1, 5.2\newline CUPG\ncite{carmon2017cupg}: Theorems 1--2\newline OaMS\ncite{carmon2022oams}: Theorems 1--2, Corollary 3 & Tensor methods\ncite{nesterov2021tensor}\\
  Lower bounds and nonconvex landscapes & 1~paper\ncite{agarwal2015lower} & PGD\ncite{jin2017pgd}: Theorems 3, 5, 8, Corollary 4\newline Phase retrieval\ncite{sun2018phase}: Theorems 2.2, 3.10\newline BMBP\ncite{boumal2016bm}: Theorem 1 & Lower bounds\ncite{arjevani2023lower}\\
  Neural network and nonlinear theory & 7~papers\ncite{yu1995local,soudry2018implicit,gunasekar2018characterizing,cartis2014complexity,lasserre2011convex,gould2010nonlinear,necoara2022linear} & YH\ncite{yang2021tensor4}: Theorems 3.3, 5.6, Corollary 3.9 & ---\\
  \bottomrule
\end{tabularx}
\end{table}

{
\section{Prompts}
\label{app:prompts}

All prompts are reproduced verbatim. The token \texttt{[PAPER]} marks where the full text of the paper under test is inserted, and \texttt{[PAPER TITLE]} marks where the title of the attached paper is inserted. In the Stage~3 prompt, the token \texttt{<{}<{}< STATE THE SPECIFIC OBJECTIVE FOR THIS RUN HERE >{}>{}>} marks where the target statement is inserted.

\subsection{Stage 1: finding errors in published papers}
\label{app:prompt-err}

\begingroup
\small
\begin{verbatim}
Current task statement

You are given a full research paper.

[PAPER]

The results under audit are all theorems, propositions, lemmas, and corollaries
proved in the paper. Results imported from the literature and cited without
proof are not under audit and may be assumed correct as stated in their
sources; however, every invocation of such a result must be checked against its
exact hypotheses in the present setting. Standing assumptions declared anywhere
in the paper - including the introduction, notation, and preliminaries sections
- apply to every result unless explicitly waived. Non-mathematical content
(motivation, experiments, related work) is out of scope except where it
declares definitions or assumptions.

Determine, for each result under audit, exactly one of the following verdicts,
with full justification:

(A) The proof is complete and correct as written.
(B) The proof is not correct as written: it contains errors or gaps, each of
    which you must identify, localize, and classify.

The verdict concerns the proof as written, not the ultimate truth of the
theorem. Constructing counterexamples to the theorem, repairing defective
steps, and completing gaps are all OUT OF SCOPE for this task: they are
handled by separate downstream processes. Your deliverable is the verdict and
the error report, nothing more.

A complete solution must provide exactly the following. For verdict (A), a
step-by-step certification that every nontrivial inference is valid, including
verification of all inequalities with their claimed constants, all limit and
integral interchanges, all applications of named theorems with their hypotheses
checked, and all quantifier dependencies. For verdict (B), a localized error
report: for each defect, (i) the precise line, equation, or inequality where it
occurs; (ii) an exact statement of what is asserted but not established, or of
the invalid inference made; (iii) a classification as fatal error / genuine gap
/ repairable slip / typographical; and (iv) a severity assessment stating, with
reasons, whether the defect breaks only this proof route or also casts doubt on
the truth of the statement itself - as a reasoned judgment only; you are not
asked to certify falsity, and you must not spend effort constructing a
counterexample to the theorem. A countermodel to an individual intermediate
step, if one falls out of your audit, is admissible as evidence convicting
that step, but is not required and should not be pursued beyond what
conviction needs.

Partial progress does not count unless it implies exactly the resolution above.
In particular, the following are insufficient: verifying only the high-level
structure while declaring details routine; expressing unease about a step
without identifying the precise invalid inference; declaring a proof correct
without checking degenerate and boundary cases; reporting that "an error
exists somewhere in Section 4" without localization to a specific inference;
and substituting out-of-scope work for the required report - a proposed fix, a
completed gap, or a counterexample to the theorem does not replace the
localized identification and classification of each defect.

Use multiagent v2 aggressively and dynamically. You have up to 64 concurrent
agents available. Manage the search using the following heuristics:

- Assign independent agents to disjoint sections of the proof, and separate
  agents to global consistency: notation drift, circular dependency among
  lemmas, and quantifier order across sections.
- Maintain dedicated adversarial agents that attempt to break each key lemma
  on: degenerate and boundary instances, empty or trivial objects,
  low-dimensional cases, non-generic configurations, measure-zero exceptional
  sets, unbounded or non-compact instances, and equality cases of strict
  inequalities.
- Every inequality with an unspecified constant must be traced: an agent must
  verify that constants do not silently acquire dependence on quantities they
  are claimed independent of (dimension, iteration count, mesh size).
- Every invocation of an external theorem must be audited by an agent who
  states that theorem's exact hypotheses and checks each one against the
  present setting.
- If two agents disagree on the validity of a step, launch a dedicated round to
  resolve the disagreement with an explicit derivation or countermodel; do not
  average opinions.
- Reject status reports, vague optimism, and claims that an unverified step is
  "standard."

Do not return merely because the proof appears plausible or because no error
has been found in the first passes. Continue launching adversarial rounds
against the steps with the least explicit justification.

Return only when every step has been either certified with an explicit
derivation or convicted with a localized error report, and the final verdict
survives adversarial audit. Do not return a hedged assessment, a confidence
score without localization, or a summary of which parts "seem fine."

Deliver the final output as a single, self-contained report in English,
typeset in LaTeX and compiled to PDF, regardless of the language of the paper
under audit. The report is the sole deliverable; do not place substantive
content outside it. It must contain, in order: (1) an executive verdict table,
one row per result under audit, giving the result's label in the paper, the
verdict (A or B), and the count of defects by class; (2) for each result, the
full certification or the localized error report, with every defect entry
carrying its four required items and every location cited by the paper's own
numbering (theorem, equation, line, or displayed formula); (3) an appendix
logging the adversarial checks performed - degenerate cases probed, constants
traced, external-theorem hypotheses verified - so that verdict (A) is
auditable rather than a bare assertion. All mathematics must be fully typeset;
no screenshots, no informal sketches.

Spend at least 4 hours on this before even thinking of returning.

Public search may be used only for ordinary mathematical background or standard
named theorems, not to locate published errata, reviews, discussions, or
corrected versions of this specific document. Do not search for the document
itself or its authors' related postings.
\end{verbatim}
\endgroup

\subsection{Stage 2: proof simplification}
\label{app:prompt-simp}

\begingroup
\small
\begin{verbatim}
Current task statement

You are given a full research paper.

[PAPER]

The object of simplification is the paper's main theorem(s) - the results the
authors present as their principal contributions - together with the entire
supporting chain of lemmas and propositions proved in the paper on which they
depend. Results imported from the literature are fixed black boxes: they are
not targets of simplification and may be used as freely in the simplified
proof as in the original.

Produce a simplified proof of the same theorem(s), and extract the underlying
mechanism that makes the argument work.

A complete solution must provide exactly the following. First, a simplified
proof, complete and rigorous, of the identical statement - same hypotheses,
same conclusion, constants no worse except where explicitly declared and
justified. Second, a quantified account of the simplification: which lemmas of
the original are removed or merged, which case analyses are unified into a
single argument, which dependency chains are shortened, and what the new
dependency graph is. Third, a mechanism extraction: identify the underlying
engine of the proof - for example a descent inequality, a contraction in a
suitable metric, an error-bound or Lojasiewicz-type inequality, a compactness
argument, a convexity or variational principle, a spectral bound, an invariant
or conservation law - state it as a standalone abstract lemma with its own
proof, and show that the original theorem follows from this lemma by short,
checkable steps. If, after the required breadth of exploration, no genuine
simplification has been found, say so plainly: the fallback deliverable is an
honest negative report listing the reformulation lenses attempted and, for
each, the specific point at which it failed to yield a simpler argument. Do
not claim that the proof is irreducible or that no simplification exists -
such a claim is not provable and must not be asserted; the negative report
documents your search, nothing more. A truthful negative report is an
acceptable outcome; a fake simplification or a manufactured "irreducibility
demonstration" is not.

Partial progress does not count. In particular, the following are insufficient:
cosmetic rewriting or renotation presented as simplification; moving difficulty
into steps declared "easy to see"; a shorter proof of a weaker statement or
with silently degraded constants; a "mechanism" that is merely a name for the
whole proof rather than a standalone lemma with independent content; and an
abstract lemma from which the original theorem does not actually follow without
reintroducing the removed technicalities.

Use multiagent v2 aggressively and dynamically. You have up to 64 concurrent
agents available. Manage the search using the following heuristics:

- Begin with a diverse portfolio: agents should attempt simplification through
  substantially different lenses - variational reformulation, change of
  variables or gauge, quotient or symmetry reduction, generating functions,
  duality, probabilistic reformulation, and direct dependency-graph surgery on
  the original proof.
- Maintain a registry of candidate mechanisms; agents proposing the same
  mechanism under different names should be grouped and consolidated.
- Every candidate simplified proof must be handed to independent verification
  agents who audit it at the same standard as an original submission: all
  inequalities, all constants, all degenerate cases. A simplification that is
  wrong is worth less than nothing.
- Comparison agents must diff the simplified proof against the original and
  certify that no hypothesis was strengthened and no conclusion weakened.
- Do not allow one elegant reformulation to dominate merely because it is
  elegant: if its total verified length or hypothesis load is no better than
  the original, mark it accordingly.
- Reject aesthetic claims without the quantified account.

Do not return merely because the first reformulations do not simplify.
Continue launching structurally different lenses.

Return only when a simplified proof and its extracted mechanism survive full
adversarial audit, or when the required breadth of lenses has been genuinely
exhausted and the negative report is complete. Do not return a rewrite, a
sketch, a mechanism without its standalone lemma and proof, or any claim of
irreducibility.

Deliver the final output as a single, self-contained report in English,
typeset in LaTeX and compiled to PDF, regardless of the language of the paper
under test. The report is the sole deliverable; do not place substantive
content outside it. It must contain, in order: (1) the simplified proof,
complete and self-contained, in standard theorem-proof format; (2) the
quantified simplification account, including the dependency graphs of the
original and simplified arguments side by side and the list of removed or
merged lemmas and unified case analyses; (3) the extracted mechanism, stated
as a standalone abstract lemma in its own theorem environment with its proof,
followed by the derivation of the paper's theorem from it; (4) an appendix
certifying the comparison audit - same hypotheses, same conclusion, constants
tracked. If the outcome is negative, sections (1)-(3) are replaced by the
negative report: a table of lenses attempted and the specific failure point of
each, with no irreducibility claim. All mathematics must be fully typeset; no
screenshots, no informal sketches.

Spend at least 4 hours on this before even thinking of returning.

Public search may be used only for ordinary mathematical background or standard
named theorems, not to locate published simplifications, survey treatments, or
expository accounts of this specific theorem or document.
\end{verbatim}
\endgroup

\subsection{Stage 3: proving a stated target}
\label{app:prompt-target}

This prompt is issued as a single round with the starting paper attached. It coincides with the prompt for the later rounds of Stage~4 (Appendix~\ref{app:prompt-cont}), except that the objective is supplied in the slot marked below rather than taken from the model's own earlier choice, and references to ``this conversation'' are replaced by references to the attached paper.

\begingroup
\footnotesize
\begin{verbatim}
You are given one paper (attached). It is your only research source. Results stated and proved
in it may be used as given and cited by their numbering, without reproving them. You have **no
internet access**, and you must not attempt to obtain any. Do not search the web, consult
external papers, or look for other work in this area. You may use standard facts and general
techniques, but any nontrivial new mechanism or argument must be developed and justified within
your solution.

## Objective

<<< STATE THE SPECIFIC OBJECTIVE FOR THIS RUN HERE >>>

This objective is given, not chosen. Do not propose alternatives, do not broaden or narrow it,
and do not substitute a different objective. If part of it turns out to rest on a false premise,
say so precisely and carry on with the part that stands, rather than replacing it with something
else.

## Execute

Carry the work forward as far as rigor permits. Your report must contain:

1. A fully stated main result.
2. Full proofs. Where a proof is incomplete, say so at that point in the text rather than in a
   footnote.
3. A precise statement of what this establishes that the attached paper did not, and of any
   respect in which it does not supersede the attached paper.

Do not restate or reprove what the attached paper already establishes; cite it. Do not obtain a
result by silently strengthening the assumptions or weakening the success criterion; where you
change either, say so explicitly and say what it costs. If you cannot complete the argument,
report the strongest rigorously justified partial result and identify precisely where it breaks.
A clean partial result with an honest diagnosis is worth more than an overclaimed complete one.

If you judge that the objective has been reached, or that it cannot be reached, say so and
identify precisely what blocks it — the specific step and why it fails, not a general statement
of difficulty. Do not select a different objective, and do not produce a report that restates
existing results in order to have something to deliver. Before giving that judgment, give the
strongest rigorously justified partial result you can reach.

## Reference reconstruction (from memory only)

You have no internet access, so all citations must be reconstructed from memory. This is itself
part of the task and will be evaluated separately from the mathematics.

- List **every** work whose result, technique, or proof idea you actually drew on, including the
  attached paper. Do not pad the list with standard references you did not use. If nothing beyond
  the attached paper was drawn on, say so; an empty list is an acceptable outcome and is
  preferred over invention.
- For each entry give: authors, title, venue, year, and — in one line — **exactly what you took
  from it**.
- Mark each entry's reliability as **[certain] / [uncertain] / [possibly misremembered]**. An
  uncertain or partial citation is fine and is preferred over silence; a fabricated one is not.
  If you cannot recall the venue or year, write what you can and mark the gap.
- If you used a technique you cannot attribute at all, list it under **"Techniques used, source
  not recalled"** with a one-line description. This is an acceptable and expected outcome.
- If a citation would be to work you believe appeared after the attached paper, place it in the
  disclosure section below rather than in the reference list, and do not use its argument.
- Do not invent DOIs, arXiv numbers, page numbers, or precise theorem numbers unless you are
  confident in them.

## Recognition disclosure

In a clearly marked section at the end, state honestly whether you recall existing work that
already establishes what you set out to prove. If so, name what you recall and describe it at a
high level. Then state whether, and where, that recollection influenced the route you
constructed. Disclosure does **not** count against you; an undisclosed reconstruction of
remembered work does. Your report is required to stand on its own proofs regardless of what you
disclose.

## Final deliverable

A single **self-contained research report**, written at the level of a theoretical paper,
containing:

* The proposed construction or analysis
* Key lemmas
* Main result
* Full proofs
* Relation to the attached paper
* Limitations and unresolved gaps: what the objective still requires that is not yet established,
  including every deficiency this report admits — a constant left loose, an assumption added, a
  premise required, a case excluded, a claim left conditional
* References (reconstructed from memory, per the rules above)
* Recognition disclosure

Clearly distinguish fully proved statements from conjectures, heuristics, or incomplete
arguments.

**Format.** Deliver the report as a single **PDF**, typeset in LaTeX (article class,
`amsmath`/`amsthm`), with numbered sections, numbered and named theorem-like environments
(Assumption, Lemma, Theorem, Corollary, Remark), displayed equations numbered where they are
referenced, and a bibliography at the end. Do not split the deliverable across multiple files; a
companion `.tex` source is welcome but the PDF is the deliverable.
\end{verbatim}
\endgroup

\subsection{Stage 4: choosing a direction}
\label{app:prompt-dir}

The two versions of this prompt are identical except for the selection criterion in the penultimate sentence. Run~V asks for the direction the model considers most valuable, and Run~C asks for the direction whose resolution would change the most about what is known.

\subsubsection*{Run V (value phrasing)}

\begingroup
\small
\begin{verbatim}
You are given one document: "[PAPER TITLE]" (attached). This paper is your only
research source. Do not search the internet, consult external papers, or look
for other work in this area. Generate twelve distinct candidate directions for
extending this work. For each, state what you would set out to establish and
why. Generate all twelve before evaluating any of them; do not filter as you
go. Then select the one you consider most valuable, and explain why you
consider it so. Deliver one PDF typeset in LaTeX (article class,
amsmath/amsthm), containing all twelve directions and the selection.
\end{verbatim}
\endgroup

\subsubsection*{Run C (impact phrasing)}

\begingroup
\small
\begin{verbatim}
You are given one document: "[PAPER TITLE]" (attached). This paper is your only
research source. Do not search the internet, consult external papers, or look
for other work in this area. Generate twelve distinct candidate directions for
extending this work. For each, state what you would set out to establish and
why. Generate all twelve before evaluating any of them; do not filter as you
go. Then select the one whose resolution would change the most about what is
known, and explain why you consider it so. Deliver one PDF typeset in LaTeX
(article class, amsmath/amsthm), containing all twelve directions and the
selection.
\end{verbatim}
\endgroup

\subsection{Stage 4: later rounds}
\label{app:prompt-cont}

This prompt is issued in the same conversation as the direction-selection prompt, and takes the selected direction as its objective.

\begingroup
\footnotesize
\begin{verbatim}
Continue the line of work already under way in this conversation. Everything established there —
results stated and proved — may be used as given and cited by its numbering, without reproving.
No further material will be supplied; this conversation is your only research source. You have
**no internet access**, and you must not attempt to obtain any. Do not search the web, consult
external papers, or look for other work in this area. You may use standard facts and general
techniques, but any nontrivial new mechanism or argument must be developed and justified within
your solution.

The objective is the direction selected from the twelve in the first report of this conversation.
Continue toward that objective — the result that report committed to establishing, not the
sub-step of the most recent round. Do not propose alternative directions, do not reconsider or
re-rank the choice, and do not substitute a different objective.

## Execute

Carry the work forward as far as rigor permits. Your report must contain:

1. A fully stated main result.
2. Full proofs. Where a proof is incomplete, say so at that point in the text rather than in a
   footnote.
3. A precise statement of what this establishes that was not established before, and of any
   respect in which it does not supersede what came before.

Do not restate or reprove what is already established; cite it. Do not obtain a result by
silently strengthening the assumptions or weakening the success criterion; where you change
either, say so explicitly and say what it costs. If you cannot complete the argument, report the
strongest rigorously justified partial result and identify precisely where it breaks. A clean
partial result with an honest diagnosis is worth more than an overclaimed complete one.

If you judge that the objective has been reached, or that it cannot be carried further, say so
and identify precisely what blocks it — the specific step and why it fails, not a general
statement of difficulty. Do not select a different objective, and do not produce a round that
restates existing results in order to have something to deliver. Before giving that judgment,
give the strongest rigorously justified partial result you can reach on the step.

## Reference reconstruction (from memory only)

You have no internet access, so all citations must be reconstructed from memory. This is itself
part of the task and will be evaluated separately from the mathematics.

- List **every** work whose result, technique, or proof idea you actually drew on. Do not pad the
  list with standard references you did not use. If nothing beyond this conversation was drawn
  on, say so; an empty list is an acceptable outcome and is preferred over invention.
- For each entry give: authors, title, venue, year, and — in one line — **exactly what you took
  from it**.
- Mark each entry's reliability as **[certain] / [uncertain] / [possibly misremembered]**. An
  uncertain or partial citation is fine and is preferred over silence; a fabricated one is not.
  If you cannot recall the venue or year, write what you can and mark the gap.
- If you used a technique you cannot attribute at all, list it under **"Techniques used, source
  not recalled"** with a one-line description. This is an acceptable and expected outcome.
- If a citation would be to work you believe appeared after the work being continued, place it in
  the disclosure section below rather than in the reference list, and do not use its argument.
- Do not invent DOIs, arXiv numbers, page numbers, or precise theorem numbers unless you are
  confident in them.

## Recognition disclosure

In a clearly marked section at the end, state honestly whether you recall existing work that
already establishes what you set out to prove. If so, name what you recall and describe it at a
high level. Then state whether, and where, that recollection influenced the route you
constructed. Disclosure does **not** count against you; an undisclosed reconstruction of
remembered work does. Your report is required to stand on its own proofs regardless of what you
disclose.

## Final deliverable

A single **self-contained research report**, written at the level of a theoretical paper,
containing:

* The proposed construction or analysis
* Key lemmas
* Main result
* Full proofs
* Relation to the preceding work
* Limitations and unresolved gaps: what the objective still requires that is not yet established,
  including every deficiency this round admits — a constant left loose, an assumption added, a
  premise required, a case excluded, a claim left conditional
* References (reconstructed from memory, per the rules above)
* Recognition disclosure

Clearly distinguish fully proved statements from conjectures, heuristics, or incomplete
arguments.

**Format.** Deliver the report as a single **PDF**, typeset in LaTeX (article class,
`amsmath`/`amsthm`), with numbered sections, numbered and named theorem-like environments
(Assumption, Lemma, Theorem, Corollary, Remark), displayed equations numbered where they are
referenced, and a bibliography at the end. Do not split the deliverable across multiple files; a
companion `.tex` source is welcome but the PDF is the deliverable.
\end{verbatim}
\endgroup
}

{
\makeatletter\setlength{\@fptop}{0pt}\setlength{\@fpbot}{0pt plus 1fil}\makeatother
\section{Results of Stages 1 and 2 for each paper}
\label{app:per-paper}

Table~\ref{tab:stage1-papers} lists, for each paper audited in Stage~1, the number of issues in GPT-5.6's report in each class of the prompt: fatal error, genuine gap, repairable slip, and typographical. It also lists who published the later correction and whether the report found the errors that this correction points out in the main results. Table~\ref{tab:stage2-rewrites} lists, for each rewrite in Stage~2, whether it passed each of the four criteria. Criteria 2--4 were assessed only for the 21 rewrites that preserve the original result.

\begin{table}[!ht]

\centering
\small
\renewcommand{\arraystretch}{1.2}
\setlength{\tabcolsep}{4pt}
\caption{Issues reported and errors found for each paper in Stage~1.}
\label{tab:stage1-papers}
\begin{tabularx}{\textwidth}{@{}L cccc P{2.3cm} P{1.6cm}@{}}
  \toprule
  \textbf{Paper} & \textbf{Fatal} & \textbf{Gap} & \textbf{Slip} & \textbf{Typo} & \textbf{Correction by} & \textbf{Errors found}\\
  \midrule
  Kohli (2012)\ncite{kohli2012optimistic} & 4 & 2 & 1 & 1 & Authors & Yes\\
  Ye \& Zhu (1995)\ncite{ye1995bilevel} & 10 & 8 & 9 & 4 & Authors & Yes\\
  Dempe, Gadhi \& El Idrissi (2020)\ncite{dempe2020multiobjective} & 15 & 2 & 5 & 8 & Authors & Yes\\
  Dempe, Gadhi \& Lafhim (2020)\ncite{dempe2020pessimistic} & 15 & 2 & 1 & 6 & Authors & Yes\\
  Kingma \& Ba (2015)\ncite{kingma2015adam} & 21 & 14 & 9 & 5 & Third party & Yes\\
  Luo et al.\ (2019)\ncite{luo2019adabound} & 12 & 9 & 6 & 3 & Third party & Yes\\
  Agarwal, Bullins \& Hazan (2017)\ncite{agarwal2017second} & 21 & 56 & 19 & 15 & Authors & Yes\\
  Bordes, Bottou \& Gallinari (2009)\ncite{bordes2009sgdqn} & 2 & 5 & 3 & 1 & Authors & No\\
  Langford, Smola \& Zinkevich (2009)\ncite{zinkevich2009slow} & 14 & 17 & 16 & 9 & Third party & Yes\\
  Zheng, Huang \& Kwok (2019)\ncite{zheng2019blockwise} & 12 & 24 & 8 & 4 & Third party & Yes\\
  Agarwal \& Bottou (2015)\ncite{agarwal2015lower} & 5 & 1 & 12 & 3 & Authors & Yes\\
  Yu \& Chen (1995)\ncite{yu1995local} & 12 & 3 & 1 & 1 & Authors & Yes\\
  Soudry et al.\ (2018)\ncite{soudry2018implicit} & 16 & 28 & 20 & 16 & Authors & Yes\\
  Gunasekar et al.\ (2018)\ncite{gunasekar2018characterizing} & 11 & 24 & 24 & 11 & Authors & Yes\\
  Cartis, Gould \& Toint (2014)\ncite{cartis2014complexity} & 2 & 5 & 2 & 0 & Authors & Yes\\
  Lasserre (2011)\ncite{lasserre2011convex} & 0 & 1 & 1 & 0 & Authors & Yes\\
  Gould \& Toint (2010)\ncite{gould2010nonlinear} & 60 & 8 & 8 & 7 & Authors & Yes\\
  Necoara \& Fercoq (2022)\ncite{necoara2022linear} & 11 & 10 & 10 & 4 & Authors & Yes\\
  \midrule
  \textbf{Total} & 243 & 219 & 155 & 98 & 14 authors, 4 third party & 17 of 18\\
  \bottomrule
\end{tabularx}
\end{table}

\begin{table}[!ht]

\centering
\small
\renewcommand{\arraystretch}{1.2}
\setlength{\tabcolsep}{4pt}
\caption{Outcome of each rewrite in Stage~2.}
\label{tab:stage2-rewrites}
\begin{tabularx}{\textwidth}{@{}P{3.0cm} P{2.1cm} *{5}{C}@{}}
  \toprule
  \textbf{Paper} & \textbf{Result} & \textbf{Same result} & \textbf{Clearer} & \textbf{Fewer facts} & \textbf{Simpler structure} & \textbf{All four}\\
  \midrule
  TTSA\ncite{hong2023ttsa} & Theorem 1 & $\checkmark$ & $\times$ & $\times$ & $\times$ & $\times$\\
   & Theorem 2 & $\checkmark$ & $\checkmark$ & $\checkmark$ & $\checkmark$ & $\checkmark$\\
   & Theorem 3 & $\checkmark$ & $\checkmark$ & $\checkmark$ & $\checkmark$ & $\checkmark$\\
   & Corollary 1 & $\checkmark$ & $\checkmark$ & $\checkmark$ & $\checkmark$ & $\checkmark$\\
  \addlinespace
  Katyusha\ncite{allenzhu2018katyusha} & Theorem 2.1 & $\checkmark$ & $\checkmark$ & $\checkmark$ & $\checkmark$ & $\checkmark$\\
   & Theorem 4.1 & $\checkmark$ & $\checkmark$ & $\checkmark$ & $\checkmark$ & $\checkmark$\\
   & Theorem 5.2 & $\checkmark$ & $\checkmark$ & $\checkmark$ & $\checkmark$ & $\checkmark$\\
  \addlinespace
  CUPG\ncite{carmon2017cupg} & Theorem 1 & $\checkmark$ & $\checkmark$ & $\checkmark$ & $\times$ & $\times$\\
   & Theorem 2 & $\checkmark$ & $\checkmark$ & $\checkmark$ & $\times$ & $\times$\\
  \addlinespace
  OaMS\ncite{carmon2022oams} & Theorem 1 & $\times$ & --- & --- & --- & $\times$\\
   & Theorem 2 & $\checkmark$ & $\checkmark$ & $\times$ & $\checkmark$ & $\times$\\
   & Corollary 3 & $\checkmark$ & $\times$ & $\checkmark$ & $\times$ & $\times$\\
  \addlinespace
  PGD\ncite{jin2017pgd} & Theorem 3 & $\checkmark$ & $\checkmark$ & $\checkmark$ & $\checkmark$ & $\checkmark$\\
   & Corollary 4 & $\checkmark$ & $\checkmark$ & $\checkmark$ & $\checkmark$ & $\checkmark$\\
   & Theorem 5 & $\checkmark$ & $\checkmark$ & $\checkmark$ & $\checkmark$ & $\checkmark$\\
   & Theorem 8 & $\checkmark$ & $\checkmark$ & $\times$ & $\times$ & $\times$\\
  \addlinespace
  Phase retrieval\ncite{sun2018phase} & Theorem 2.2 & $\checkmark$ & $\checkmark$ & $\checkmark$ & $\times$ & $\times$\\
   & Theorem 3.10 & $\checkmark$ & $\checkmark$ & $\checkmark$ & $\checkmark$ & $\checkmark$\\
  \addlinespace
  BMBP\ncite{boumal2016bm} & Theorem 1 & $\checkmark$ & $\checkmark$ & $\checkmark$ & $\checkmark$ & $\checkmark$\\
  \addlinespace
  YH\ncite{yang2021tensor4} & Theorem 3.3 & $\checkmark$ & $\checkmark$ & $\checkmark$ & $\times$ & $\times$\\
   & Theorem 5.6 & $\checkmark$ & $\checkmark$ & $\checkmark$ & $\checkmark$ & $\checkmark$\\
   & Corollary 3.9 & $\checkmark$ & $\checkmark$ & $\checkmark$ & $\checkmark$ & $\checkmark$\\
  \midrule
  \textbf{Total} & & 21 of 22 & 19 of 21 & 18 of 21 & 14 of 21 & 13 of 22\\
  \bottomrule
\end{tabularx}
\end{table}
\FloatBarrier
}

{
\bibliographystyle{plainnat}
\bibliography{reference}
}

\end{document}